\documentclass[11pt,reqno]{amsart}
\usepackage{amssymb}
\usepackage{hyperref}
\hypersetup{colorlinks=true,linkcolor=black,citecolor=black,urlcolor=blue,
  pdftitle={Binomial edge rings of complete multipartite graphs},
  pdfauthor={Akihiro Higashitani and Manami Saito}}
\newtheorem{theorem}{Theorem}[section]
\newtheorem{proposition}[theorem]{Proposition}
\newtheorem{lemma}[theorem]{Lemma}

\theoremstyle{definition}
\newtheorem{example}[theorem]{Example}
\theoremstyle{remark}
\newtheorem{remark}[theorem]{Remark}
\providecommand{\cal}[1]{\mathcal{#1}}
\newcommand{\kk}{\Bbbk}
\newcommand{\ZZ}{\mathbb Z}
\newcommand{\RR}{\mathbb R}

\newcommand{\R}{{\cal R}}
\newcommand{\F}{{\cal F}}

\DeclareMathOperator{\ini}{in}
\DeclareMathOperator{\relint}{relint}
\DeclareMathOperator{\gp}{gp}
\newcommand{\arxivref}[1]{\href{https://arxiv.org/abs/#1}{arXiv:#1}}
\title{Binomial edge rings of complete multipartite graphs}
\author{Akihiro Higashitani}
\address{Department of Pure and Applied Mathematics, Graduate School of Information Science and Technology, Osaka University, Suita, Osaka 565-0871, Japan}
\email{higashitani@ist.osaka-u.ac.jp}
\author{Manami Saito}
\address{Department of Pure and Applied Mathematics, Graduate School of Information Science and Technology, Osaka University, Suita, Osaka 565-0871, Japan}
\email{u992583b@ecs.osaka-u.ac.jp}
\date{}

\begin{document}
\begin{abstract}
In this paper, we prove that the binomial edge ring of a complete multipartite graph with at least three parts is a normal Cohen--Macaulay domain.
For a diagonal monomial order, we describe the exponents of its initial monomials as the integral solutions of a finite system of linear inequalities.
In particular, the ring has a finite SAGBI basis with respect to every diagonal monomial order. 
We also characterize the complete multipartite graphs for which the binomial edge ring is Gorenstein.
\end{abstract}
\maketitle

\section{Introduction}
Let $G$ be a finite simple graph on the vertex set $[N]=\{1,\ldots,N\}$ with the edge set $E(G)$, and let $\kk$ be a field. 
Let $T=\kk[x_1,\ldots,x_N,y_1,\ldots,y_N]$ be the polynomial ring with $2N$ variables and let \[f_{ij}=x_i y_j-x_j y_i \in T\] for $1\le i<j\le N$. 
The \emph{binomial edge ring} of $G$, introduced in~\cite{Hig}, is the subalgebra 
\[ \R(G)=\kk[f_{ij}:  \{i,j\}\in E(G)]\subseteq T. \]
For the complete graph $K_N$, the generators are all the maximal minors of the matrix with rows $(x_1,\ldots,x_N)$ and $(y_1,\ldots,y_N)$.
Thus, $\R(K_N)$ is the Pl\"ucker algebra of the Grassmannian $\operatorname{Gr}_\kk(2,N)$ of two-dimensional subspaces of $\kk^N$.
For a general graph, $\R(G)$ is the subalgebra generated by the Pl\"ucker coordinates indexed by its edges.

For a monomial order $<$ on $T$, write $\ini_{<}(f)$ for the largest monomial of a nonzero polynomial $f$. 
The \emph{initial algebra} of a subalgebra $B\subseteq T$ is generated by all $\ini_{<}(f)$ with $0\ne f\in B$. 
A set of elements of $B$ whose initial monomials generate this algebra is called a \emph{SAGBI basis} of $B$.
Initial algebras also give some information when the existence of a finite SAGBI basis is not known. 
For a finitely generated homogeneous subalgebra $B$ of a polynomial ring and any monomial order $<$, 
Ikeda~\cite[Corollary~6.5]{Ike} proved that $\dim B=\dim\ini_{<}(B)$ even when $\ini_{<}(B)$ is not Noetherian. 
Note that a finitely generated homogeneous algebra can have an initial algebra that is not finitely generated (see, e.g., \cite{HT}). 

For complete bipartite graphs, 
the first author constructed a SAGBI basis of $\R(K_{a,b})$ with $2\le a\le b$ and proved that the corresponding initial algebra is a Hibi ring~\cite[Theorems~1.1 and~1.2]{Hig}, 
where a Hibi ring is the monomial algebra associated with the order ideals of a finite poset (see Section~\ref{sec:hibi} for more details). 
It follows from this description that $\R(K_{a,b})$ is Cohen--Macaulay, and that it is Gorenstein if and only if $a=2$ or $a=b$~\cite[Corollary~1.3]{Hig}.
When $a=1$, the graph is a tree and its binomial edge ring is a polynomial ring~\cite[Example~4.3]{Hig}.
Lin and Shen~\cite{LS} extended the study of SAGBI bases to the bipartite graphs associated with skew Ferrers diagrams. 
They proved that their binomial edge rings are normal Cohen--Macaulay domains and determined their Krull dimensions.

In this paper, we determine which monomials belong to the initial algebra for complete multipartite graphs. Its finite generation follows from this description. 
Let $G=K_{n_1,\ldots,n_s}$ be the complete multipartite graph with nonempty parts $V_1,\ldots,V_s$, where $|V_i|=n_i$ for $i=1,\ldots,s$ and let $N=\sum_{i=1}^s n_i$. 
Two vertices are adjacent if and only if they belong to different parts.
Since the case $s=2$ is covered by~\cite{Hig}, we assume $s\ge3$ throughout this paper. 
We call a monomial order $<$ \emph{diagonal} if $\ini_{<}(f_{ij})=x_i y_j$ holds for all $i<j$. Our main results are the following.

\begin{theorem}\label{thm:cm}
Let $G$ be a complete multipartite graph with at least three parts. Then $\R(G)$ is a normal Cohen--Macaulay domain of dimension $2N-3$, where $N$ is the number of vertices of $G$.  
For every diagonal monomial order, its initial algebra is the normal affine monoid algebra given by the inequalities in Theorem~\ref{thm:semi}.
\end{theorem}

\begin{theorem}\label{thm:gor}
Let $G=K_{n_1,\ldots,n_s}$, where $s\ge3$ and $1 \leq n_1\le\cdots\le n_s$.
Then $\R(G)$ is Gorenstein if and only if one of the following holds:
\begin{enumerate}
\item[\textup{(i)}] $s=3$, and $(n_1,n_2,n_3)=(1,1,b)$ or $(1,a,a)$ with $a,b \ge1$; 
\item[\textup{(ii)}] $s\ge4$, and $(n_1,\ldots,n_s)=(1,\ldots,1)$ or $(1,\ldots,1,s-2)$. 
\end{enumerate}
\end{theorem}
Note that $G$ is the complete graph $K_s$ when all parts have size one. 

An organization of this paper is as follows. 
In Section~\ref{sec:pre}, we recall the facts about initial algebras, products of binomials, and normal affine monoids used below. 
In Section~\ref{sec:initial}, we describe the initial algebra by linear inequalities, determine the lattice points in the relative interior of its cone, and prove Theorem~\ref{thm:cm}. 
In Section~\ref{sec:gor}, we use these lattice points to prove Theorem~\ref{thm:gor}.
Finally, in Section~\ref{sec:hibi}, we give explicit SAGBI bases for $K_{1,a,a}$ and $K_{1,\ldots,1,s-2}$ and identify their initial algebras with Hibi rings.

\section*{Acknowledgements}
The first author was partially supported by JSPS KAKENHI grants JP24K00521 and JP24K00534.

\bigskip
\section{Preliminaries}\label{sec:pre}
In this section, we recall the fundamental materials on SAGBI basis, initial algebras, products of binomials and normal affine monoids for the proofs of our main results. 
\subsection{Initial algebras and SAGBI bases}\label{sec:sagbi}
Fix a monomial order $<$ on $T$. 
Let $B\subseteq T$ be a subalgebra and let $\ini_<(B)=\kk[\ini_<(f):0\ne f\in B]$, called the initial algebra of $B$. 
To obtain a finite SAGBI basis, it suffices to find monomial generators $M_1,\ldots,M_r$ of $\ini_<(B)$ and choose $F_i\in B$ with $\ini_<(F_i)=M_i$ for each $i$. 
Remark that the initial algebra is not necessarily generated by the initial monomials of the given generators of $B$ (see Example~\ref{ex:edge}). 

Let $B$ be a graded $\kk$-subalgebra of $T$, and suppose that $A=\ini_{<}(B)$ is a normal affine monoid algebra. 
By Hochster's theorem~\cite[Theorem~6.3.5]{BH}, $A$ is Cohen--Macaulay. 
Since both normality and Cohen--Macaulayness pass from $A$ to $B$ (see, e.g., \cite{CHV}), $B$ is a normal Cohen--Macaulay domain. 
Moreover, Gorensteinness for $A$ is equivalent to Gorensteinness for $B$. 
In fact, with the grading induced from $T$, $B$ and its initial algebra $A$ have the same Hilbert series. 
Since both are Cohen--Macaulay domains, the equivalence of Gorensteinness follows from Stanley's theorem~\cite[Theorem~4.4]{Stanley}. 
Throughout this paper, we use the grading of $\R(G)$ and its initial algebra by half the total degree, in particular, every edge binomial has degree one.

\subsection{Products of binomials}
For distinct indices $i,j$, we use the convention $f_{ji}=-f_{ij}$. 
When we record a product of $f_{ij}$'s, we write the indices of each factor in increasing order. 
Represent $F=f_{i_1j_1}\cdots f_{i_dj_d}$ by an array whose $k$-th column is $\begin{pmatrix}i_k \\ j_k\end{pmatrix}$, where we let $i_k<j_k$. 
We call $F$ \emph{standard} if the factors can be ordered so that 
\[ i_1\le\cdots\le i_d \;\;\text{ and }\;\;  j_1\le\cdots\le j_d.\] 
Fix a diagonal monomial order $<$, e.g., the lexicographic order with $x_1>\cdots>x_N>y_1>\cdots>y_N$. 

\begin{lemma}\label{lem:std}
The standard products form a $\kk$-basis of $\R(K_N)$ and have distinct initial monomials.
Every product of $f_{ij}$'s can be written as a linear combination of standard products in which each vertex occurs as often as in the original product. 
\end{lemma}
\begin{proof}
Given a product $\widetilde{F}=f_{i_1j_1}\cdots f_{i_dj_d}$ of binomials, 
order the factors by their upper entries at first, and within each block of equal upper entries, order them by their lower entries. 
If the lower row is not weakly increasing, then $\widetilde{F}$ contains $f_{ij}$ and $f_{pq}$ with $i<p<q<j$. 
Here, we have the identity \[ f_{ij}f_{pq}=f_{iq}f_{pj}-f_{ip}f_{qj},\] 
so let us replace a factor $f_{ij}f_{pq}$ of $\widetilde{F}$ by the right-hand side of this identity. 
Reorder the columns in each term as before. In the first term, the upper row has not changed, 
while the lower row is lexicographically smaller since one $j$ in the block with upper entry $i$ is replaced by $q<j$. 
In the second term, the upper row is lexicographically larger, since $p$ is replaced by $q>p$. 
Thus the tuple $(-i_1,\ldots,-i_d,j_1,\ldots,j_d)$ decreases lexicographically in both terms. 
There are only finitely many such tuples for fixed $d$, so the replacements terminate.
Hence we see that standard products span $\R(K_N)$ over $\kk$. 

For a standard product, the lists of $x$-indices and $y$-indices in increasing order recover its two rows. 
Thus, distinct standard products have distinct initial monomials. This proves linear independence. 
\end{proof}

\subsection{Normal affine monoids}
For the introduction to affine monoids and their associated monoid algebras, see \cite{BG}. 
An \emph{affine monoid} $S$ is a finitely generated additive submonoid of $\ZZ^d$ for some $d$. 
Its group of differences is $\gp(S)=\{u-v:u,v\in S\}$, and its real cone $\RR_{\ge0}S$ consists of the linear combinations of its elements with nonnegative real numbers. 
The monoid is called \emph{positive} if $S\cap(-S)=\{0\}$, and \emph{normal} if $S=\RR_{\ge0}S \cap\gp(S)$. 
The monoid algebra $\kk[S]$ is the $\kk$-algebra generated by $\{X^u:u\in S\}$. 
An affine monoid $S$ is normal if and only if $\kk[S]$ is integrally closed in its field of  fractions (cf. \cite[Section~6.1]{BH}). 

Suppose that $S$ is positive and normal and has a grading $d:S\to\ZZ_{\geq 0}$ with $d(v)>0$ for $v\ne0$. 
Set $C=\RR_{\ge0}S$, and let $\relint(C)$ denote the relative interior. 
It is known by \cite[Theorem~6.3.5]{BH} that $\kk[S]$ is Cohen--Macaulay and its canonical module is isomorphic to the ideal 
\begin{equation}\label{eq:ds}
J=\bigoplus_{u\in S^\circ}\kk X^u, \;\; \text{ where } S^\circ=\relint(C)\cap\gp(S). 
\end{equation}
See \cite[Section~6.3]{BH} for more details. 
It follows that $\kk[S]$ is Gorenstein if and only if \[S^\circ=g+S\;\;\text{ for some }g\in S^\circ.\]
We will use this fact to give a characterization of Gorenstein binomial edge rings for complete multipartite graphs.

\bigskip
\section{The initial algebra of a complete multipartite graph}\label{sec:initial}

The goal of this section is to describe the initial algebras of complete multipartite graphs in terms of certain positive cones. 

\subsection{Products of binomials and their membership}
Let us consider the binomial edge ring of the complete multipartite graph $G=K_{n_1,\ldots,n_s}$ with nonempty parts $V_1,\ldots,V_s$, and let $N=\sum_{i=1}^sn_i$. 
For a product $F$ of $d$ binomials $f_{ij}$ for $1 \leq i<j \leq N$, where $ij$ is not necessarily an edge of $G$, 
let $e_\nu(F)$ be the number of its $2d$ indices belonging to $V_\nu$, counted with multiplicity. In particular, $e_1(F)+\cdots+e_s(F)=2d$. 
If each factor corresponds to an edge of $G$, then $e_\nu(F)\le d$: an edge has at most one endpoint in $V_\nu$. 

The next lemma characterizes membership of products of binomials in terms of $e_\nu(F)$. 
\begin{lemma}\label{lem:exchange}
A product $F$ of $d$ binomials $f_{ij}$ belongs to $\R(G)$ if and only if $e_\nu(F)\le d$ for every $\nu$. 
The standard products satisfying these inequalities form a $\kk$-basis of $\R(G)$. 
\end{lemma}
\begin{proof}
``Only if'' part: Every monomial in the expansion of $F$ uses exactly $e_\nu(F)$ variables from $\{x_i,y_i:i\in V_\nu\}$ counted with multiplicity. 
Every element of $\R(G)$ of degree $d$ is a linear combination of products of $d$ binomials corresponding to edges. 
No monomial in such a product uses more than $d$ variables from $V_\nu$ for any $\nu$. 

\noindent
``If'' part: Suppose that the inequalities $e_\nu(F) \leq d$ hold for any $\nu$. 
We use induction on the number of factors whose two indices belong to the same part. 
If this number is zero, then $F$ is already a product of binomials corresponding to edges. 
Otherwise, choose a factor $f_{ij}$ both of whose indices $i$ and $j$ belong to $V_\nu$. 
Let $r,t,u$ be the numbers of factors having two, one, and no indices in $V_\nu$, respectively. Then \[ 2r+t=e_\nu(F) \le d=r+t+u.\]
Hence $u\ge r\ge1$, so some factor $f_{pq}$ has both indices outside $V_\nu$. In the identity $f_{ij}f_{pq}=f_{ip}f_{jq}-f_{iq}f_{jp}$, 
each of two binomials on the right-hand side joins $V_\nu$ to $V_{\nu'}$ with $\nu' \neq \nu$. Hence all of $ip,jq,iq,jp$ correspond to edges. 
In each new product, the number of factors on nonedges decreases. Therefore, by induction hypothesis, we obtain $F\in\R(G)$. 

Finally, Lemma~\ref{lem:std} implies the second assertion, as desired.  
\end{proof}

\begin{example}\label{ex:edge}
Take $G=K_{2,2,2}$ with parts $\{1,2\}$, $\{3,4\}$ and $\{5,6\}$. Neither $f_{12}$ nor $f_{34}$ is an edge binomial, 
but $f_{12}f_{34}=f_{13}f_{24}-f_{14}f_{23}\in\R(G)$ holds. 
On the other hand, its initial monomial is $x_1x_3y_2y_4$ and this cannot be a product of initial monomials of edge binomials. 
In fact, the factor containing $y_2$ would have to be $x_1y_2$, though $\{1,2\}$ is not an edge. 
\end{example}

\subsection{Description of the initial algebra by inequalities}
Write $X^v=x^\alpha y^\beta=\prod_{i=1}^N x_i^{\alpha_i}y_i^{\beta_i}$ for an exponent $v=(\alpha,\beta)\in \ZZ_{\geq 0}^{2N}$. 
Throughout this section, let the monomial order be diagonal, i.e., the initial monomial of $f_{ij}$ with $i<j$ is always $x_iy_j$. 
The initial monomial of a product of $d$ binomials has $d$ factors of each kind of $x_i$'s and $y_i$'s, 
and neither $x_N$ nor $y_1$ occurs. Therefore, we work in the lattice
\[ L=\left\{(\alpha,\beta)\in\ZZ^{2N}: \alpha_N=\beta_1=0,\quad \sum_{i=1}^N\alpha_i=\sum_{j=1}^N\beta_j\right\}.\]
For $v\in L$, let
\begin{align*}
D_k(v)&=\sum_{i<k}\alpha_i-\sum_{j\le k}\beta_j \;\; (2\le k<N) \;\text{ and}\\
w_\nu(v)&=\sum_{i=1}^N\alpha_i-\sum_{i\in V_\nu}(\alpha_i+\beta_i)   \;\; (1\le\nu\le s).
\end{align*}
The following describes the initial algebras of $\R(G)$. 
\begin{theorem}\label{thm:semi}
For every labeling of the vertices and every diagonal monomial order $<$ for that labeling, we have $\ini_<(\R(G))=\kk[S]$, where 
\begin{equation}\label{eq:semi}
 S=\{v=(\alpha,\beta)\in L:\ \alpha,\beta\ge0,\ D_k(v)\ge0\ (2\le k<N),\ w_\nu(v)\ge0\ (1\le\nu\le s)\}. 
\end{equation}
Here $\alpha,\beta\ge0$ means that every coordinate is nonnegative. The monoid $S$ is positive, normal and finitely generated.
\end{theorem}
\begin{proof}
First, we prove $\ini_<(\R(G))\subseteq\kk[S]$. 
Let $F=\prod_{\ell=1}^d f_{i_\ell j_\ell}$ be a standard product of $d$ binomials satisfying $e_\nu(F) \leq d$ for every $\nu$, and write
\[  \ini_<(F)=\prod_{\ell=1}^d x_{i_\ell}y_{j_\ell}=X^v \;\text{ with }\; v=(\alpha,\beta) \in \ZZ^{2N}.\]
Since $i_\ell<j_\ell$ for every $\ell$, neither $x_N$ nor $y_1$ occurs in $\ini_<(F)$. Moreover, both the total $x$-degree and the total $y$-degree are $d$. 
Hence, $v\in L$ and $\alpha,\beta\ge0$. For $2\le k<N$, if $j_\ell\le k$, then $i_\ell<k$. Therefore, we have 
\[  D_k(v)=\#\{\ell:i_\ell<k\}-\#\{\ell:j_\ell\le k\}\ge0.\]
Furthermore, for each part $V_\nu$, the number of entries of $F$ in $V_\nu$ is $e_\nu(F)=\sum_{i\in V_\nu}(\alpha_i+\beta_i)$. 
Thus $d-e_\nu(F) = w_\nu(v) \ge0$, proving $v\in S$. 
Hence $\ini_<(F)\in\kk[S]$. By Lemmas~\ref{lem:std} and~\ref{lem:exchange}, 
these standard products form a basis of $\R(G)$ and have distinct initial monomials. 
Therefore the initial monomial of any nonzero element of $\R(G)$ is the initial monomial of one of these basis elements. 
This proves $\ini_<(\R(G))\subseteq\kk[S]$.

Conversely, let us prove $\kk[S]\subseteq\ini_<(\R(G))$. 
Let $v=(\alpha,\beta)\in S$ and let $d=\sum_i\alpha_i=\sum_i\beta_i$. List the indices 
$i_1\le\cdots\le i_d$ and $j_1\le\cdots\le j_d$ so that each $i$ occurs $\alpha_i$ times in the first list and $\beta_i$ times in the second. 
We claim that $i_\ell<j_\ell$ for every $\ell$. 
Suppose, on the contrary, that $i_t\ge j_t$ for some $t$, and put $k=j_t$. 
Since $\beta_1=\alpha_N=0$, we have $2\le k\le i_t\le N-1$. 
At least $t$ entries of the second list are at most $k$, whereas at most $t-1$ entries of the first list are less than $k$.
Thus $D_k(v)<0$, contradicting $v\in S$. 
Hence $F=\prod_{\ell=1}^d f_{i_\ell j_\ell}$ is a standard product with $\ini_<(F)=X^v$. Moreover, since $w_\nu(v) \geq 0$ holds for every $\nu$, we have 
\[  e_\nu(F)=\sum_{i\in V_\nu}(\alpha_i+\beta_i)=d-w_\nu(v)\le d.\]
Hence $F\in\R(G)$ by Lemma~\ref{lem:exchange}. Therefore we obtain $X^v\in\ini_<(\R(G))$. 

Finally, let $C$ be the rational polyhedral cone in $L_{\RR}=L\otimes_{\ZZ}\RR$ defined by the inequalities in~\eqref{eq:semi}. 
Since $S=C\cap L$, Gordan's lemma says that $S$ is finitely generated. 
If $u\in\gp(S)$ and $mu\in S$ for some positive integer $m$, then $u\in L$ and $u\in C$, so $u\in S$. 
Thus $S$ is normal. Since every element of $S$ has nonnegative coordinates, $S$ is positive, as required. 
\end{proof}

In particular, since the monoid $S$ is finitely generated, $\R(G)$ has a finite SAGBI basis with respect to every diagonal monomial order.

\subsection{Description of the canonical module of the initial algebra}

By~\eqref{eq:ds}, the canonical module of $\kk[S]$ is determined by the points of $S$ in the relative interior of $C$. 
First, we simplify the inequalities defining $C$. 

Regard $\alpha_i$ and $\beta_i$ as coordinate functions on $L_{\RR}=L\otimes_{\ZZ}\RR$, and let  
\[\F_0=\{\alpha_i,\beta_i,D_i:2\le i<N\} \;\;\text{ and }\;\; \F=\F_0\cup\{w_\nu:n_\nu\ge2\}. \]
We claim that 
\[  C=\{v\in L_{\RR}:\ell(v)\ge0\text{ for every }\ell\in\F\}. \]
In fact, the inequalities $\alpha_1\ge0$ and $\beta_N\ge0$ follow from 
\begin{equation}\label{eq:ends}
  \alpha_1=D_2+\beta_2 \;\;\text{ and }\;\; \beta_N=D_{N-1}+\alpha_{N-1}. 
\end{equation}
Regarding a singleton part $V_\nu=\{i\}$, if $1<i<N$, then 
\[  w_\nu(v)  =\sum_{j=1}^N\alpha_j-\alpha_i-\beta_i  =D_i(v)+\sum_{h<i}\beta_h+\sum_{h>i}\alpha_h. \]
If $i=1$, then $w_\nu(v)=\sum_{h>1}\alpha_h$; if $i=N$, then $w_\nu(v)=\sum_{h<N}\beta_h$. 
Thus the inequality $w_\nu\ge0$ with $n_\nu =1$ may also be omitted. 

For $1\le i<j\le N$, let $a_{ij}\in L$ be the exponent vector of $x_i y_j$. By definition, we have 
\begin{equation}\label{eq:values}
  D_k(a_{ij})=
  \begin{cases}
    1 & \text{if }i<k<j,\\
    0 & \text{otherwise},
  \end{cases}
  \;\;\text{ and }\;\; w_\nu(a_{ij})=1-|\{i,j\}\cap V_\nu|. 
\end{equation}
In particular, if $\{i,j\}$ is an edge, then $w_\nu(a_{ij})\ge0$ for every $\nu$, with equality when the edge intersects with $V_\nu$ and value one when it is disjoint from $V_\nu$. 

\begin{lemma}\label{lem:interior}
We have $\gp(S)=L$ and \[  S^\circ=\{u\in L:\ell(u)\ge1\text{ for every }\ell\in\F\}.\]
\end{lemma}
\begin{proof}
First, we construct a point $\tau\in L$ such that $\ell(\tau)>0$ for every $\ell\in\F$. Let \[v=\sum_{1\le i<j\le N}a_{ij}.\]
For $2\le k<N$, both $\alpha_k(v)$ and $\beta_k(v)$ are positive, and $D_k(v)\ge D_k(a_{1N})=1$. Thus $\ell(v)>0$ for every $\ell\in\F_0$.
To make the remaining forms positive, let $e=\sum_{\{i,j\}\in E(G)}a_{ij}$. 
We have $\ell(e) \geq 0$ for every $\ell \in \F_0$. Moreover, since $s \geq 3$, there is an edge disjoint from $V_\nu$ for each $\nu$. 
Therefore, $w_\nu(e)\ge1$ by~\eqref{eq:values}. It follows that $\tau=v+me$ has the required property for every sufficiently large integer $m$. 

Now, we prove $\gp(S)=L$. The inclusion $\gp(S) \subset L$ is clear. 
Let $u\in L$. Since $\ell(\tau)>0$ for every $\ell\in\F$, we have $q\tau+u\in C\cap L=S$ for every sufficiently large integer $q$. 
Since $q\tau\in S$ as well, we obtain $u=(q\tau+u)-q\tau\in\gp(S)$. Hence $L \subset \gp(S)$ also follows. 

Finally, a point $u\in C$ belongs to its interior if all the inequalities are strict. 
Conversely, if $\ell(u)=0$ for some $\ell\in\F$, then $u-\varepsilon\tau\notin C$ for every $\varepsilon>0$. 
Since each $\ell$ takes integer values on $L$, the assertion follows. 
\end{proof}

\begin{proof}[Proof of Theorem~\ref{thm:cm}]
Normality and Cohen--Macaulayness follow from Theorem~\ref{thm:semi} and Section~\ref{sec:sagbi}. 
Moreover, we have $\gp(S)=L$ by Lemma~\ref{lem:interior}, so $\dim\R(G)=\dim\kk[S]=\operatorname{rank}L=2N-3$.
\end{proof}

\bigskip
\section{Gorenstein binomial edge rings}\label{sec:gor}

The goal of this section is to prove Theorem~\ref{thm:gor}. 

First, we discuss a necessary condition for $\R(G)$ to be Gorenstein by using the description of $S^\circ$. 
Suppose that $S^\circ=g+S$. Thus $\kk[S]$ is Gorenstein, and so is $\R(G)$ by Section~\ref{sec:sagbi}. 
Since $g\in S^\circ$, we have $\ell(g)\ge1$ for every $\ell\in\F$ by Lemma~\ref{lem:interior}. 
Let us determine $g$ when $\ell(g)=1$ for every $\ell\in\F_0$. Then $\alpha_i(g)=\beta_i(g)=D_i(g)=1$ for $2\le i<N$. 
By~\eqref{eq:ends}, we also have $\alpha_1(g)=\beta_N(g)=2$. 
Thus the only possible $g$ is the vector $\gamma\in L$ given by
\begin{equation}\label{eq:gamma}
  \gamma=a_{1N}+\sum_{i=1}^{N-1}a_{i,i+1}. 
\end{equation}
In fact, $D_k(\gamma)=1$ for $2\le k<N$ since only $a_{1N}$ contributes to $D_k(\gamma)$. 
Note that we have $X^\gamma=x_1^2y_N^2\prod_{i=2}^{N-1}x_i y_i$ with its degree $N$. 
Since the total exponent of $x_i$ and $y_i$ in $X^\gamma$ is two for every $i$, we conclude that 
\begin{equation}\label{eq:gammavalues}
  \ell(\gamma)=1\quad(\ell\in\F_0)\;\;\text{ and }\;\; w_\nu(\gamma)=N-2n_\nu\quad(1\le\nu\le s).
\end{equation}

The following lemma discusses a labeling of the vertices for which each form in $\F$ attains the value one on $S^\circ$. 
\begin{lemma}\label{lem:height}
Suppose that $s\ge4$, or that $s=3$ and at least two parts have size at least two. 
Then there is a labeling of the vertices such that, for every $\ell\in\F$, there exists $b_\ell\in S^\circ$ with $\ell(b_\ell)=1$. 
\end{lemma}

\begin{proof}
We choose the labeling so that, for every part $V$ of size at least two, there are three vertices $i<j<k$ outside $V$ such that both $\{i,j\}$ and $\{j,k\}$ are edges. 
If $s\ge4$, then we may take one vertex from each of three distinct parts outside $V$ and arrange them in increasing order. 
Suppose $s=3$. If all three parts have size at least two, then we may assign the labels $1,\ldots,6$ to vertices in $V_1,V_2,V_3,V_1,V_2,V_3$, respectively. 
If exactly one part is a singleton $\{j\}$, then we may place one vertex of each of the other two parts before $j$ and all remaining vertices after $j$. 

Fix $\ell\in\F_0$. We start with $\gamma$ given in \eqref{eq:gamma}, on which $\ell$ has value one. Note that $\gamma$ does not necessarily belong to $S^\circ$. 
So let us add $a_{pq}$ with $\{p,q\} \in E(G)$ to make all the $w_\nu$ positive without changing $\ell(\gamma)$. 
For each part $V$ of size at least two, take $i<j<k$ outside $V$ as above. Then we have \[  \ell(a_{ij})=0 \quad\text{or}\quad \ell(a_{jk})=0.\] 
In fact, $x_i y_j$ and $x_j y_k$ have no common variable, and the open intervals $(i,j)$ and $(j,k)$ are disjoint.
For each part $V_\nu$ with $n_\nu\ge2$, choose $e_{\ell,\nu}\in\{a_{ij},a_{jk}\}$ such that $\ell(e_{\ell,\nu})=0$, and let $e_\ell=\sum_{\nu:\,n_\nu\ge2}e_{\ell,\nu}$. 
Then $\ell(e_\ell)=0$. Furthermore, $w_\nu(e_\ell)\ge1$ whenever $n_\nu\ge2$: the edge chosen for 
$V_\nu$ is disjoint from $V_\nu$, and every other chosen edge
contributes a nonnegative value. Since all forms in $\F_0$ are
nonnegative on $e_\ell$ and take value one on $\gamma$, it follows
from Lemma~\ref{lem:interior} that $b_\ell=\gamma+me_\ell\in S^\circ$ for every sufficiently large integer $m$, while $\ell(b_\ell)=1$. 

It remains to consider $\ell=w_\nu$ with $n_\nu\ge2$.
Choose any $\tau\in S^\circ$, put $c=w_\nu(\tau)\ge1$, and take
two vertices $i<j$ in $V_\nu$. Then $w_\nu(a_{ij})=-1$, whereas
$w_\mu(a_{ij})=1$ for $\mu\ne\nu$ by~\eqref{eq:values}.
Since every form in $\F_0$ is nonnegative on $a_{ij}$, the point
$b_\ell=\tau+(c-1)a_{ij}$ still satisfies all the strict
inequalities and has $w_\nu(b_\ell)=1$.
\end{proof}

\begin{proposition}\label{prop:obstruction}
Under the hypotheses of Lemma~\ref{lem:height}, if $\R(G)$ is
Gorenstein, then
\begin{equation}\label{eq:test}
  N-2n_\nu=1 \;\text{ holds whenever }n_\nu\ge2.
\end{equation}
\end{proposition}
\begin{proof}
Use the labeling in Lemma~\ref{lem:height}. If $\R(G)$ is Gorenstein, then so is $\kk[S]$. Hence $S^\circ=g+S$ holds for some $g\in S^\circ$ by~\eqref{eq:ds}. 
For each $\ell\in\F$, it follows from Lemmas~\ref{lem:interior} and~\ref{lem:height} that \[  \ell(g)=\min_{u\in S^\circ}\ell(u)=1.\]
The equalities for $\ell\in\F_0$ imply $g=\gamma$, as shown above. Therefore, for every part with size at least two, 
we conclude that $1=w_\nu(g)=w_\nu(\gamma)=N-2n_\nu$, proving~\eqref{eq:test}.
\end{proof}

\begin{example}
Let $G=K_{2,2,2}$ with parts $\{1,2\}$, $\{3,4\}$ and $\{5,6\}$ as in Example~\ref{ex:edge}.
We show that the following two monomials are distinct minimal generators of the canonical module of $\kk[S]$: 
\[  M=X^\gamma=x_1^2y_6^2\prod_{i=2}^{5}x_i y_i  \;\; \text{and}\;\;  M'=X^{\gamma+a_{12}}=M x_1y_2.\]
First, both monomials belong to the canonical module. In fact, every form in $\F_0$ takes value one on $\gamma$ and is nonnegative on $a_{12}$. 
The values of $(w_1,w_2,w_3)$ on $\gamma$ are $(2,2,2)$. Since both vertices $1$ and $2$ lie in the first part, adding $a_{12}$ changes these values to $(1,3,3)$. 
Thus both exponents belong to $S^\circ$ by Lemma~\ref{lem:interior}. 

To check minimality, let $u=(\alpha,\beta)\in S^\circ$. Then $\alpha_i,\beta_i\ge1$ for $2\le i\le5$, and $\alpha_1,\beta_6\ge2$ by~\eqref{eq:ends}. Hence, 
\[\alpha_1+\cdots+\alpha_5 =\beta_2+\cdots+\beta_6 \ge 6.\]
If the equality holds, then every coordinate in these two sums must equal its lower bound, so $u=\gamma$. 
Thus $M$ is the unique monomial of degree $6$ in the canonical module, and it is a minimal generator. 
On the other hand, $M'$ has degree $7$. If it is not minimal, then we can write $M'=X^uX^v$ with $u\in S^\circ$ and $0\ne v\in S$. 
Since the degree of $X^u$ must be $6$, we have $X^u=M$, but then $X^v=M'/M=x_1y_2$, which does not belong to $\kk[S]$, a contradiction.  

Hence, $\R(G)$ is not Gorenstein. Proposition~\ref{prop:obstruction} also shows this since $N=6$, $n_\nu=2$ for $\nu=1,2,3$ and $N-2n_\nu=2 \neq 1$ hold. 
\end{example}

Next, we see in the following proposition that the same vector $\gamma$ in~\eqref{eq:gamma} that gave the necessary condition also proves the sufficiency. 
\begin{proposition}\label{prop:suff}
Suppose that $N-2n_\nu=1$ for every part of size at least two. Then $S^\circ=\gamma+S$ and $\R(G)$ is Gorenstein. 
\end{proposition}
\begin{proof}
By~\eqref{eq:gammavalues}, we have $\ell(\gamma)=1$ for every $\ell\in\F$. Hence, for $v\in L$, we see that 
\[ v\in S^\circ \ \Longleftrightarrow\ \ell(v)\ge1\text{ for all }\ell\in\F  \ \Longleftrightarrow\ \ell(v-\gamma)\ge0\text{ for all }\ell\in\F \ \Longleftrightarrow\ v-\gamma\in S.\]
This means that $S^\circ = \gamma+S$ and the ideal in~\eqref{eq:ds} is generated by $X^\gamma$, i.e., $\R(G)$ is Gorenstein. 
\end{proof}

Now, we are ready to give a complete characterization of Gorenstein binomial edge rings of complete multipartite graphs. 
\begin{proof}[Proof of Theorem~\ref{thm:gor}]
(i) Let $s=3$. \\
``Only if'' part: If all parts have size at least two, then by adding the three equations in~\eqref{eq:test}, 
we obtain that \[(N-2n_1)+(N-2n_2)+(N-2n_3)=3 \ \Longleftrightarrow \ N=3,\] 
where we have $n_1+n_2+n_3=N$, a contradiction to $N\ge6$. Moreover, if the sizes of the parts are $(1,a,b)$ with $2\le a\le b$, then \eqref{eq:test} says that 
\[N-2a=1 \;\;\text{ and }N-2b=1,\]
i.e., $N=1+2a=1+2b$. Hence, $a=b$. 

\noindent
``If'' part: Proposition~\ref{prop:suff} proves the case of $(n_1,n_2,n_3)=(1,a,a)$. 
For $(1,1,b)$, Lemma~\ref{lem:height} is not applicable, but we observe that $\R(G)$ is a polynomial ring. 
In fact, let us label the two singleton vertices $1$ and $N=b+2$ and the other vertices $2,\ldots,b+1$.  
Then the edge binomials have the initial monomials \[  x_1y_N,\qquad x_1y_i \;\;\text{ and }\;\; x_i y_N \quad (2\le i<N)\]
with respect to a diagonal monomial order.  
These monomials are algebraically independent. 
Hence the edge binomials are algebraically independent, so $\R(K_{1,1,b})$ is a polynomial ring.

(ii) Let $s\ge4$. \\
``Only if'' part: Suppose that $\R(G)$ is Gorenstein. By Proposition~\ref{prop:obstruction}, every part of size at least two has size $(N-1)/2$. 
If there are two such parts, then only one vertex would remain for the other $s-2\ge2$ parts, a contradiction. 
Thus either all parts are singletons or there is exactly one part of size $b\ge2$. In the latter case, $N=b+s-1$, so $N-2b=1$ implies $b=s-2$. \\ 
``If'' part: The case of $K_{1,\ldots,1}=K_N$ is nothing but the Pl\"ucker algebra, which is well-known to be Gorenstein. 
If the part sizes are $(1,\ldots,1,s-2)$, then $N=2s-3$, so we have $N-2(s-2)=1$. This is Gorenstein by Proposition~\ref{prop:suff}. 
\end{proof}

\bigskip
\section{Hibi rings for two families}\label{sec:hibi}
For complete bipartite graphs, a suitable ordering of the vertices gives a Hibi ring as the initial algebra~\cite{Hig}. 
In this section, we give explicit SAGBI bases and identify the initial algebras as Hibi rings for two families in Theorem~\ref{thm:gor}: 
$K_{1,a,a}$ with $a\ge2$ and $K_{1,\ldots,1,s-2}$ with $(s-1)$ $1$'s and $s\ge4$. 
Note that $\R(K_{1,1,b})$ is isomorphic to a polynomial ring as mentioned in the proof of Theorem~\ref{thm:gor}. 

For a finite poset $\Pi$ equipped with a partial order $\preceq$, 
an \emph{order ideal} is a subset $I$ of $\Pi$ such that $p\in I$ and $q \preceq p$ imply $q\in I$. 
Note that the empty set is regarded as an order ideal. 
Write ${\cal J}(\Pi)$ for the set of order ideals. The \emph{Hibi ring} of $\Pi$ is the subalgebra 
\[ \kk[\Pi]=\kk[T_I:I\in{\cal J}(\Pi)], \;\text{ where } T_I=s\prod_{p\in I}t_p\;\text{ in }\;\kk[s,t_p:p\in\Pi].\]
In particular, $T_\emptyset=s$. We write $p\lessdot q$ when $p \prec q$ and there is no element strictly between them. 

For $i<j<k<l$ such that $\{i,k\},\{i,l\},\{j,k\},\{j,l\}$ are edges of $G$, let 
\[ C(i,j;k,l)=f_{ik}f_{jl}-f_{il}f_{jk}=f_{ij}f_{kl}.\]
In particular, $C(i,j;k,l)\in\R(G)$ even when $f_{ij}$ or $f_{kl}$ is not an edge binomial. 
Throughout this section, let the monomial order be diagonal, so the initial monomial of this polynomial is $x_i y_j x_k y_l$.

\providecommand{\hibinum}[1]{\number\numexpr#1\relax}
\newcount\hibicounter
\providecommand{\hibifor}[3]{\hibicounter=#1\relax
 \loop\ifnum\hibicounter<\numexpr#2+1\relax
 #3\advance\hibicounter by 1\relax\repeat}
\providecommand{\hibiput}[3]{\put(\hibinum{24*#1},\hibinum{12*(#2)}){#3}}
\providecommand{\hibinode}[3]{\hibiput{#1}{#2}{\circle*{1.7}}%
 \hibiput{#1}{#2}{\makebox(0,0)[l]{\hspace{2.5pt}{\scriptsize $#3$}}}}
\providecommand{\hibivert}[2]{\hibiput{#1}{#2}{\line(0,1){12}}}
\providecommand{\hibidiag}[3]{\hibiput{#1}{#2}{\line(#3,1){\ifnum#3<0 \hibinum{-12*(#3)}\else\hibinum{12*(#3)}\fi}}}
\providecommand{\hibitrifig}[1]{\begingroup\setlength{\unitlength}{1.85pt}\setlength{\fboxsep}{0pt}
\begin{picture}(90,\hibinum{12*(#1)+7})(-2,-3)
\hibifor{0}{#1-2}{\hibivert{0}{\hibicounter}\hibidiag{1}{\hibicounter}{-2}}
\hibifor{0}{#1-3}{\hibivert{1}{\hibicounter}}
\hibifor{1}{#1-2}{\hibivert{2}{\hibicounter}\hibidiag{2}{\hibicounter}{2}}
\hibifor{2}{#1-2}{\hibivert{3}{\hibicounter}}\ifnum#1>2 \hibidiag{3}{#1-1}{-1}\fi
\hibidiag{0}{0}{4}\hibidiag{1}{#1-2}{2}\hibidiag{0}{#1-1}{2}
\hibidiag{2}{#1-1}{-2}\hibidiag{2}{#1-1}{1}
\hibifor{0}{#1-1}{\hibinode{0}{\hibicounter}{c_{\hibinum{#1-\hibicounter}}}}
\hibifor{0}{#1-2}{\hibinode{1}{\hibicounter}{q_{\hibinum{#1-1-\hibicounter}}}}
\hibifor{1}{#1-2}{\hibinode{2}{\hibicounter}{h_{\hibinum{\hibicounter+2}}}}
\hibifor{2}{#1-1}{\hibinode{3}{\hibicounter}{s_{\the\hibicounter}}}
\hibinode{2}{#1-1}{u}\hibinode{1}{#1}{v}\hibinode{5/2}{#1}{w}
\end{picture}\endgroup}
\providecommand{\hibisplitfig}[1]{\begingroup\setlength{\unitlength}{1.85pt}\setlength{\fboxsep}{0pt}
\begin{picture}(114,\hibinum{12*(#1)+7})(-2,-3)
\hibifor{0}{#1-3}{\hibivert{1}{\hibicounter}\hibivert{3}{\hibicounter}}
\hibifor{0}{#1-2}{\hibidiag{1}{\hibicounter}{-2}}
\hibifor{1}{#1-2}{\hibivert{0}{\hibicounter}}\hibidiag{0}{#1-1}{2}
\hibifor{1}{#1-2}{\hibidiag{3}{\hibicounter}{2}}
\hibifor{2}{#1-2}{\hibivert{4}{\hibicounter}}\ifnum#1>2 \hibidiag{4}{#1-1}{-2}\fi
\hibidiag{1}{#1-2}{2}\hibidiag{3}{#1-2}{-2}
\hibidiag{2}{#1-1}{-2}\hibidiag{2}{#1-1}{2}
\hibifor{0}{#1-2}{\hibinode{1}{\hibicounter}{h_{\hibinum{\hibicounter+3}}}
\hibinode{3}{\hibicounter}{t_{\hibinum{#1-1-\hibicounter}}}}
\hibifor{1}{#1-1}{\hibinode{0}{\hibicounter}{s_{\hibinum{\hibicounter+1}}}}
\hibifor{2}{#1-1}{\hibinode{4}{\hibicounter}{z_{\hibinum{#1-\hibicounter}}}}
\hibinode{2}{#1-1}{u}\hibinode{1}{#1}{w}\hibinode{3}{#1}{v}
\end{picture}\endgroup}

\subsection{The case of $K_{1,a,a}$}

Label one part of size $a$ by $1,\ldots,a$, the other by
$\bar1,\ldots,\bar a$, and the singleton by $\overline{a+1}$, in that order.
Write $U=\{1,\ldots,a\}$ and $W=\{\bar1,\ldots,\overline{a+1}\}$.
Let \[P_{ir}=f_{i,\bar r} \;\;\text{ and }\;\; C_{ij;rt}=C(i,j;\bar r,\bar t) \text{ for } i<j\text{ and }r<t.\] 
Set $X_r=x_{\bar r}$ and $Y_r=y_{\bar r}$.
Besides $P_{ir}$, the edge binomials are
\[Q_r=f_{\bar r,\overline{a+1}}\text{ for }1\le r\le a,\] whose initial monomial is $X_rY_{a+1}$. 

\begin{figure}[ht]
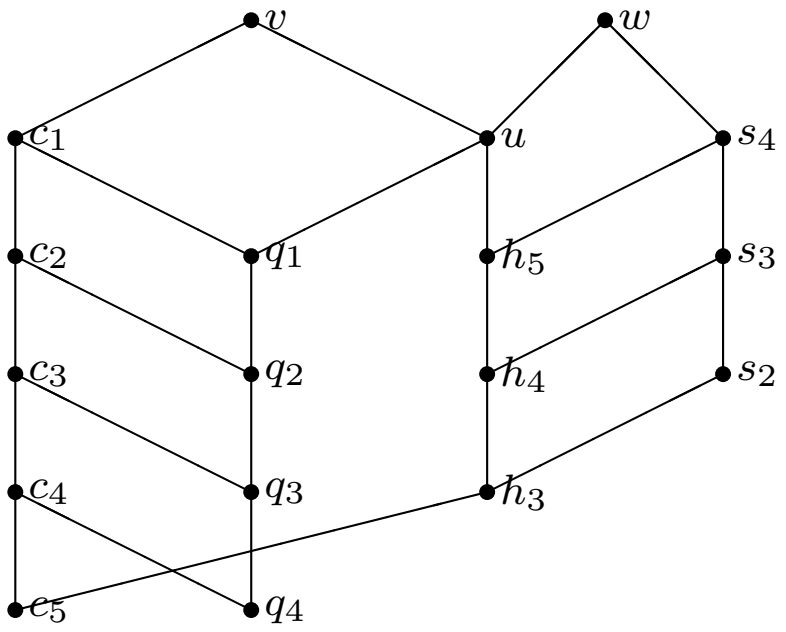

\centering\hibitrifig{5}
\caption{The Hasse diagram of the poset $\Pi_5$.}\label{fig:pi_5} 
\end{figure}

For $a \geq 2$, let us define the poset \[\Pi_a=\{q_1,\ldots,q_{a-1}\} \cup \{c_1,\ldots,c_a\} \cup \{h_3,\ldots,h_a\} \cup \{s_2,\ldots,s_{a-1}\} \cup \{u,v,w\}\] 
by the following relations: 
\[\begin{array}{l}
 q_{a-1} \lessdot \cdots \lessdot q_1 \lessdot u,\qquad c_a \lessdot \cdots \lessdot c_1 \lessdot v,\\
 c_a \lessdot h_3 \lessdot \cdots \lessdot h_a \lessdot u, \qquad s_2\lessdot \cdots \lessdot s_{a-1} \lessdot w, \\
 q_j \lessdot c_j \;(1\le j<a), \qquad h_{i+1}\lessdot s_i\; (2\le i<a), \;\;\text{ and }\;\; u\lessdot v,w. 
\end{array}\]
See Figure~\ref{fig:pi_5} for $\Pi_5$. 

\begin{theorem}\label{thm:hibitrip}
For $K_{1,a,a}$, the polynomials $Q_r,P_{ir},C_{ij;rt}$ form a SAGBI basis of $\R(K_{1,a,a})$, 
and the initial algebra is isomorphic to $\kk[\Pi_a]$. 
The isomorphism sends $T_I$ to the initial monomial indexed by $I$ in the table below. 
\end{theorem}
\[
\setlength{\arraycolsep}{3pt}\begin{array}{cc|ccccl}
 \text{polynomial}& \text{initial monomial}&q_\ell&\;c_\ell&\;h_\ell&\;s_\ell&\; u,v,w\\\hline
 Q_r & X_rY_{a+1} & \ell\ge r &\;-&\;-&\;-&\; -\\
 C_{ij;rt}&x_i y_j X_rY_t&\ell\ge r&\;\ell\ge t-1&\;\ell\le j&\;\ell\le i&\;-\\
 P_{ir}&x_iY_r&\mathrm{all}&\;\ell\ge r-1&\;\mathrm{all}&\;\ell\le i&\; u,\ v\ (r=1),\ w\ (i=a)
\end{array}
\]
Each row specifies an element of a SAGBI basis, its initial monomial, and the order ideal corresponding to the initial monomial. 
For example, $\ell\ge r$ in the $q_\ell$ column means that the order ideal includes the elements $q_r,\ldots,q_{a-1}$ in $\Pi_a$. 
For $a=3$, the row $C_{23;24}$ corresponds to the order ideal $I=\{q_2,c_3,h_3,s_2\}$ and $T_I \mapsto x_2y_3X_2Y_4$.
\begin{proof}
By Theorem~\ref{thm:semi}, every monomial in $\ini_<(\R(G))$ is the
initial monomial of a standard product $f_{i_1j_1}\cdots f_{i_dj_d}$,
where $i_1\le\cdots\le i_d$, $j_1\le\cdots\le j_d$, and
$i_\ell<j_\ell$ for each $\ell$. Put
\[
 h=\#\{\ell:i_\ell,j_\ell\in U\},\qquad k=\#\{\ell:i_\ell,j_\ell\in W\} \;\;\text{ and }\;\; p=\#\{\ell:i_\ell\in U,\ j_\ell\in W\}.
\]
Then $d=h+k+p$. Let $q=\#\{\ell:j_\ell=\overline{a+1}\}$.
By Lemma~\ref{lem:exchange}, the inequalities for $U$ and
$W\setminus\{\overline{a+1}\}$ give
\[ 2h+p\le d \;\;\text{ and }\;\; 2k+p-q\le d,\]
respectively. Hence $0\le k-h\le q$.

The last $k$ factors have both indices in $W$, and the last $q$ have the second index $\overline{a+1}$. Therefore, the last $k-h$
factors are of the form $Q_r$. Pair each of the remaining $h$
factors $f_{\bar r,\bar t}$ with one of the $h$ factors $f_{ij}$
having both indices in $U$. Each pair contributes
\[
 \ini_<(f_{ij})\,\ini_<(f_{\bar r,\bar t})
 =x_i y_j X_rY_t=\ini_<(C_{ij;rt}).
\]
The other $p$ factors are of the form $P_{ir}$. Thus every monomial in $\ini_<(\R(G))$ is a product of initial
monomials of the listed polynomials. 
Hence this proves that the listed polynomials form a SAGBI basis.

Next, we verify that the table lists every order ideal $I$ of $\Pi_a$ exactly once. 
\begin{itemize}
\item If $c_a\notin I$, then $I=\{q_\ell:\ell\ge r\}$ for a unique $1\le r\le a$ with $r=a$ giving the empty set. This is the row for $Q_r$. 
\item Suppose that $c_a\in I$ and $u\notin I$. Then $v,w\notin I$, and
the intersections of $I$ with the four chains have the form
\[ \{q_\ell:\ell\ge r\},\quad \{c_\ell:\ell\ge t-1\},\quad \{h_\ell:\ell\le j\} \;\text{ and }\; \{s_\ell:\ell\le i\}.\]
An empty $q$-, $h$-, or $s$-chain intersection corresponds to
$r=a$, $j=2$, or $i=1$, respectively. The relations
$q_\ell\prec c_\ell$ and $h_{\ell+1}\prec s_\ell$ impose precisely
$r<t$ and $i<j$. Thus these ideals give the row for $C_{ij;rt}$.
\item If $u\in I$, then $I$ contains $c_a$, all $q_\ell$, and
all $h_\ell$. It remains to choose a part of $c_{a-1}\prec\cdots\prec c_1\prec v$ and a part of $s_2 \prec \cdots \prec s_{a-1} \prec w$. 
These choices are independent and determine $r$ and $i$, respectively, as in the row for $P_{ir}$. 
\end{itemize}

To show that this correspondence induces an algebra isomorphism, we construct the inverse isomorphism on exponent vectors. 
Let $A_i,B_i,E_r,F_r$ denote the coordinates of $e\in L$ at
$x_i,y_i,X_r,Y_r$, respectively. Extend $h,k,d,p$ to linear forms
on $L$ by setting
\[
 h=\sum_i B_i,\qquad k=\sum_r E_r,\qquad
 d=\sum_i A_i+k,\qquad p=d-h-k.
\]
Define $\Psi_a:L\longrightarrow\ZZ\oplus\ZZ^{\Pi_a}$ by
$\Psi_a(e)=(D,(b_z)_{z\in\Pi_a})$, where
\[
\begin{aligned}
 D &= d-h,                                   & b_u &= p, & b_v &= F_1,           & b_w &= A_a,\\
 b_{q_\ell} &= p+\sum_{r\le\ell}E_r,   & b_{c_a} &= h+p, \;\; b_{c_\ell} = \sum_{r\le\ell+1}F_r \quad(\ell<a), & b_{h_\ell} &= p+\sum_{i\ge\ell}B_i,   & b_{s_\ell} &= \sum_{i\ge\ell}A_i.
\end{aligned}
\]
Substitution gives $(1,\mathbf{1}_I)$ for the initial monomial corresponding to $I$ in the table, where $\mathbf{1}_I$ is the indicator vector of $I$. 
For example, on $\ini_<(Q_r)$ and $\ini_<(C_{ij;rt})$ we have $p=0$, so $b_{q_\ell}=1$ exactly
when $\ell\ge r$. On $\ini_<(P_{ir})$ we have $p=1$ and all
$E$-coordinates are zero, so $b_{q_\ell}=1$ for every $\ell$.

The vectors $(1,\mathbf{1}_I)$ generate $\ZZ\oplus\ZZ^{\Pi_a}$ as a group. In fact, the empty set gives $(1,\mathbf{0})$, and
for each $z\in\Pi_a$ the ideals $\{y:y\preceq z\}$ and
$\{y:y\prec z\}$ give vectors whose difference is the unit vector $(0,\mathbf{1}_{\{z\}})$. 
Hence $\Psi_a$ is surjective. Since both lattices have rank
$4a-1$ and $|\Pi_a|=4a-2$, $\Psi_a$ is unimodular. It identifies
the monoid generated by the exponents of the listed initial
monomials with the monoid generated by the vectors $(1,\mathbf{1}_I)$.
Therefore, $\ini_<(\R(G))$ is isomorphic to the Hibi ring of $\Pi_a$.
\end{proof}

\subsection{The case of $K_{1,\ldots,1,s-2}$}

Write $b=s-2\ge2$. Label the singleton vertices $1,\ldots,b+1$ and the vertices of the remaining part $\bar1,\ldots,\bar b$ in that order. 
Let $U=\{1,\ldots,b+1\}$ and $W=\{\bar1,\ldots,\bar b\}$. 
Keep the notation $P_{ir}=f_{i,\bar r}$, $C_{ij;rt}=C(i,j;\bar r,\bar t)$, $X_r=x_{\bar r}$ and $Y_r=y_{\bar r}$ as above. 
The remaining edge binomials are $Q_{ij}=f_{ij}$ for $1\le i<j\le b+1$ whose initial monomial is $x_i y_j$. 

\begin{figure}[ht]
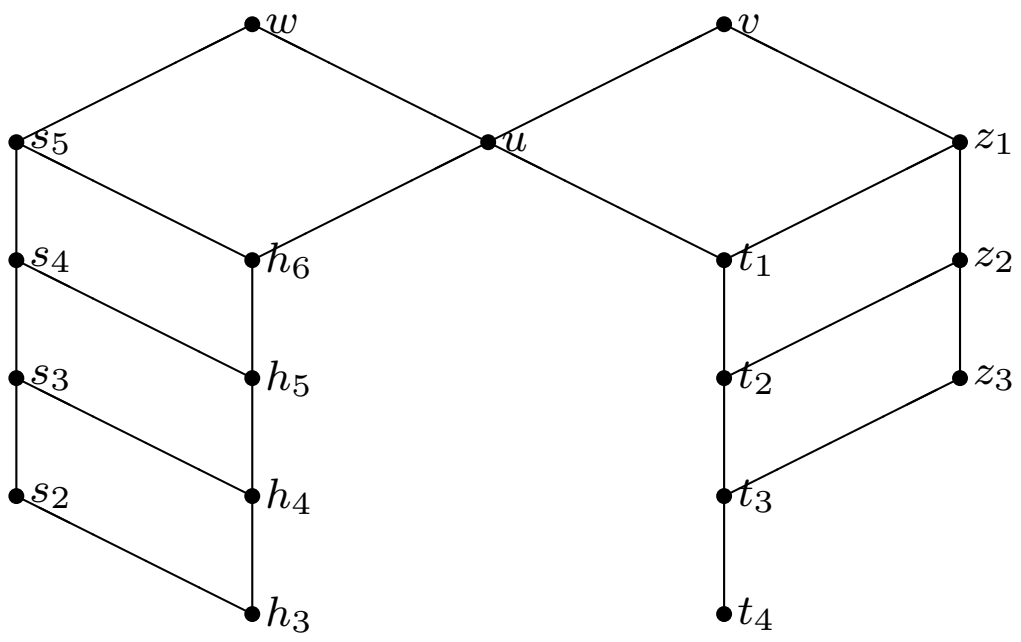

\centering\hibisplitfig{5}
\caption{The Hasse diagram of the poset $\Sigma_5$.}\label{fig:sigma_5}
\end{figure}

For $b \geq 2$, let us define \[\Sigma_b=\{h_3,\ldots,h_{b+1}\} \cup \{s_2,\ldots,s_b\} \cup \{t_1,\ldots,t_{b-1}\} \cup \{z_1,\ldots,z_{b-2}\} \cup \{u,v,w\}\]
by the following relations 
\[\begin{array}{l}
 h_3\lessdot\cdots\lessdot h_{b+1} \lessdot u,\qquad s_2 \lessdot \cdots \lessdot s_b \lessdot w,\\
 t_{b-1} \lessdot \cdots \lessdot t_1 \lessdot u,\qquad z_{b-2} \lessdot \cdots \lessdot z_1 \lessdot v. \\
 h_{i+1}\lessdot s_i \; (2\le i \leq b), \qquad t_r\lessdot z_r \; (1\le r\le b-2), \;\;\text{ and }\;\; u \lessdot v,w. 
\end{array}\]
See Figure~\ref{fig:sigma_5} for $\Sigma_5$. 

\begin{theorem}\label{thm:hibisplit}
For $K_{1,\ldots,1,b}$ with $(b+1)$ singleton parts, 
the polynomials $Q_{ij},P_{ir},C_{ij;rt}$ form a SAGBI basis of $\R(K_{1,\ldots,1,b})$, 
and the initial algebra is isomorphic to $\kk[\Sigma_b]$. 
The isomorphism sends $T_I$ to the initial monomial indexed by $I$ below. 
\end{theorem}
\[\setlength{\arraycolsep}{3pt}\begin{array}{cc|ccccl}
 \text{polynomial}& \text{initial monomial}&h_\ell&\; s_\ell&\; t_\ell&\; z_\ell&\; u,v,w\\\hline
 Q_{ij}&x_i y_j&\ell\le j&\;\ell\le i&\;-&\;-&\;-\\
 C_{ij;rt}&x_i y_j X_rY_t&\ell\le j&\;\ell\le i&\;\ell\ge r&\;\ell\ge t-1&\;-\\
 P_{ir}&x_iY_r&\mathrm{all}&\;\ell\le i&\;\mathrm{all}&\;\ell\ge r-1&\; u,\ v\ (r=1),\ w\ (i=b+1)
\end{array}\]
\begin{proof}
By Theorem~\ref{thm:semi}, every monomial in $\ini_<(\R(G))$ is the
initial monomial of a standard product $f_{i_1j_1}\cdots f_{i_dj_d}$.
As in the preceding proof, let
\[
 h=\#\{\ell:i_\ell,j_\ell\in U\},\qquad
 k=\#\{\ell:i_\ell,j_\ell\in W\} \;\;\text{ and }\;\; p=\#\{\ell:i_\ell\in U,\ j_\ell\in W\}.
\]
In this case, $W$ is a part of $G$, so Lemma~\ref{lem:exchange} gives
$2k+p\le d=h+k+p$. Hence $k\le h$. Pair each of the $k$ factors
$f_{\bar r,\bar t}$ with a distinct factor $f_{ij}$ having both
indices in $U$. Each pair contributes
\[
 \ini_<(f_{ij})\,\ini_<(f_{\bar r,\bar t})
 =x_i y_j X_rY_t=\ini_<(C_{ij;rt}).
\]
The remaining $h-k$ factors with both indices in $U$ are of the form
$Q_{ij}$, and the $p$ factors with one index in each set are of the
form $P_{ir}$. 
Hence the listed polynomials form a SAGBI basis.

Next, we verify that the table lists every order ideal $I$ of $\Sigma_b$ exactly once. 
\begin{itemize}
\item If $t_{b-1}\notin I$, then $I$ contains only elements
of the $h$- and $s$-chains. Hence
\[ I=\{h_\ell:\ell\le j\}\cup\{s_\ell:\ell\le i\},\]
where $j=2$ or $i=1$ means that the corresponding set is empty.
The relations $h_{\ell+1}\prec s_\ell$ impose precisely $i<j$.
This corresponds to $Q_{ij}$. 
\item Suppose that $t_{b-1}\in I$ and $u\notin I$. 
The intersections of $I$ with the $h$- and $s$-chains are as above. In addition, $I$
contains the elements $t_\ell$ with $\ell\ge r$ and the elements
$z_\ell$ with $\ell\ge t-1$, where $t=b$ if no $z_\ell$ belongs to $I$. 
The relations $t_\ell\prec z_\ell$ impose precisely $r<t$. 
Thus these ideals correspond to $C_{ij;rt}$.
\item If $u\in I$, then $I$ contains every $h_\ell$ and every
$t_\ell$. It remains to choose a part of the $s$-chain followed by $w$ and a part of the $z$-chain followed by $v$, in each case allowing empty. 
These choices are independent and determine $i$ and $r$, respectively, as in $P_{ir}$. 
\end{itemize}

To obtain the algebra isomorphism, use the coordinates $A_i,B_i,E_r,F_r$
and the linear forms $h,k,d,p$ on $L$ from the preceding proof.
Define $\Psi_b':L\longrightarrow\ZZ\oplus\ZZ^{\Sigma_b}$ by 
$\Psi_b'(e)=(D,(b_z)_{z\in\Sigma_b})$, where
\[
\begin{aligned}
 D &= d-k,                                & b_u &= p,                               & b_v &= F_1,                             & b_w &= A_{b+1},\\ 
 b_{h_\ell} &= p+\sum_{i\ge\ell}B_i, & b_{s_\ell} &= \sum_{i\ge\ell}A_i,  & b_{t_\ell} &= p+\sum_{r\le\ell}E_r, & b_{z_\ell} &= \sum_{r\le\ell+1}F_r.
\end{aligned}
\]
Substitution in the three rows of the table gives $(1,\mathbf{1}_I)$
for the initial monomial corresponding to $I$. For example, when
$b=3$, the initial monomial of $C_{13;13}$ is $x_1y_3X_1Y_3$.
Here $d=2$, $h=k=1$, and $p=0$, so $D=1$. The only nonzero
coordinates indexed by $\Sigma_3$ are $b_{h_3}=b_{t_1}=b_{t_2}=1$,
giving the order ideal $\{h_3,t_1,t_2\}$. 

As in the preceding proof, the vectors $(1,\mathbf{1}_I)$ for all
order ideals $I$ generate the target lattice. Hence $\Psi_b'$ is
surjective. Since $|\Sigma_b|=4b-2$ and $G$ has $2b+1$ vertices,
both lattices have rank $4b-1$. Therefore, $\Psi_b'$ is unimodular
and identifies the monoids generated by the corresponding exponent
vectors. This proves that $\ini_<(\R(G))$ is isomorphic to the
Hibi ring of $\Sigma_b$.
\end{proof}

\bigskip

In either family, the defining ideal of the initial algebra with variables $Z_I$ indexed by the order ideals 
is generated by $Z_I Z_J-Z_{I\cap J}Z_{I\cup J}$ for order ideals with $I \not\subset J$ and $J \not\subset I$ (cf. \cite{Hibi}). 
Under this isomorphism, $T_I$ has degree one if $I$ corresponds to a polynomial $P$ or a $Q$, and degree two if $I$ corresponds to a polynomial $C$.

\begin{remark}
In the posets $\Pi_a$ and $\Sigma_b$, we see that every maximal chain has length $a$ and $b$, respectively. 
Thus both posets are pure. By \cite{Hibi}, their Hibi rings are Gorenstein. 
This gives another proof of Gorensteinness for these two families. 
Here the isomorphisms need not preserve the usual grading of a Hibi ring;
the Gorenstein property is independent of the grading. 
\end{remark}

\end{document}